\documentclass[11pt]{article}
\usepackage[margin=1in]{geometry}
\usepackage[T1]{fontenc}
\usepackage{lmodern}
\usepackage{amsmath,amssymb,amsthm,mathtools}
\usepackage{enumitem}
\usepackage{microtype}
\usepackage[colorlinks=true,linkcolor=blue,citecolor=blue,urlcolor=blue]{hyperref}
\numberwithin{equation}{section}
\newtheorem{theorem}{Theorem}[section]
\newtheorem{lemma}[theorem]{Lemma}
\newtheorem{proposition}[theorem]{Proposition}
\newtheorem{corollary}[theorem]{Corollary}
\theoremstyle{definition}
\newtheorem{definition}[theorem]{Definition}
\theoremstyle{remark}
\newtheorem{remark}[theorem]{Remark}
\newcommand{\ellf}{\ell}

\newcommand{\deltaG}{\delta_G}
\title{Resolutions of three conjectures on critically frustrated signed graphs}
\author{\normalsize Zhiqian Wang$^{1}$\\
\small $^{1}$School of Mathematical Sciences, Zhejiang Normal University, Jinhua, China\\
\small Email: 1522686578@qq.com\\
}
\date{}
\begin{document}
\maketitle

\begin{abstract}
A signed graph $(G,\sigma)$ is a graph $G$ with a signature $\sigma$ labeling each edge with a positive or negative sign. Two signatures of $G$ are switching equivalent if one is obtained from the other by sequentially changing the signs of all edges in an edge-cut. The frustration index of a signed graph $(G, \sigma)$ is the minimum number of negative edges among all signatures switching equivalent to $\sigma$. A signed graph is critically $k$-frustrated if it has frustration index $k$, and the removal of any edge decreases its frustration index. A critically frustrated signed graph is indecomposable if it cannot be decomposed into the union of two or more critically frustrated signed graphs. Steffen and Naserasr et al. proposed four conjectures on the structure of critically $k$-frustrated signed graphs for any integer $k\geq 1$: (1) There are finitely many irreducible indecomposable critically $k$-frustrated signed graphs; (2) There are finitely many irreducible critically $k$-frustrated signed graphs with no pair of disjoint negative cycles; (3) Every indecomposable critically $k$-frustrated signed plane graph has
exactly $2k$ facial cycles each of which is a negative cycle; (4) Every critically $k$-frustrated signed graph $(G,\sigma)$ satisfies $\Delta(G)\leq 2k$, and $\Delta(G)=2k$ if and only if $G$ consists of $k$ negative cycles pairwise edge-disjoint but all containing the same vertex. Conjecture (2) has been verified by Z. Wang in a previous paper, and in this one, Conjecture (1) is refuted by constructing an infinite family of irreducible indecomposable critically $k$-frustrated signed graphs for any integer $k\geq 4$, whereas Conjecture (3) and (4) are verified.
\end{abstract}


\section{Introduction}
A signed graph is a graph whose edges are labelled positive or negative. Switching at a vertex set reverses the signs of the edges in its cut. The frustration index is the minimum number of negative edges over all signatures obtainable by switching. A signed graph is critically $k$-frustrated if its frustration index is $k$ and deleting any edge lowers the frustration index to $k-1$.

Cappello, Naserasr, Steffen and Wang initiated a systematic study of critically frustrated signed graphs and posed several structural conjectures in this setting \cite{CNSW}. This paper settles Conjectures 1.9, 1.11, and 1.12 of \cite{CNSW}. More precisely, Theorem~\ref{thm:infinite} disproves Conjecture 1.9 for every fixed \(k\geq4\), Theorem~\ref{thm:facial} proves Conjecture 1.11 for every \(k\geq1\), and Theorem~\ref{thm:degree} proves Conjecture 1.12 for every \(k\geq1\), including its equality characterization. The results concern three different aspects of the theory: the size and abundance of irreducible indecomposable examples; the facial structure of indecomposable critical signed plane graphs; and the degree of an arbitrary critically frustrated signed graph.

Our first result disproves the proposed finiteness of $\mathcal L^*(k)$ for every $k\geq4$, and does so within simple graphs. More precisely, for every even $n\geq4$ we construct a connected simple signed graph with $n+2k$ vertices and $2n+4k-4$ edges in $\mathcal L^*(k)$. A family of $2k$ negative cycles, each edge lying in exactly two of them, proves that the displayed signature is minimum. Equilibrated cuts then certify edge-criticality. A connected set of cubic vertices incident with every negative edge proves indecomposability, while the minimum-degree condition proves irreducibility.

Our second result proves the facial conjecture for all positive integers $k$. The main argument takes place in the plane dual. Negative faces determine a terminal set $T$, and minimum signatures correspond exactly to minimum $T$-joins. Criticality implies that every dual edge belongs to a minimum $T$-join. Seymour's theorem, applied after subdividing every dual edge, yields a laminar multiset of $2k$ $T$-cuts in which each dual edge is crossed at most twice; a counting argument makes the bound exact. The inclusion tree of this laminar family partitions the primal edges into parts. Each empty midpoint node gives a positive-index critical part, so indecomposability forces a single midpoint node. The tree is consequently a star, and a degree count forces every dual vertex to be a terminal. This is precisely the assertion that there are $2k$ faces and that all are negative.

Our third result establishes the sharp maximum-degree bound and its equality case without assumptions of planarity, connectedness, irreducibility, or indecomposability. Starting from a minimum signature, we use a submodular function on vertex sets to show that the degree of every vertex is at most $2k$. At equality, the cut inequalities yield an integral routing of all negative-edge incidences to the chosen vertex through positive edges. Pairing these paths with the negative edges produces $k$ edge-disjoint negative closed trails. Criticality forces these trails to be precisely negative cycles that partition the entire edge set.

The three results are independent in their principal techniques, so we present them in separate sections after a common set of definitions. We retain the conventions that parallel edges and loops are permitted unless simplicity is explicitly asserted; a loop contributes two to degree and is a cycle of length one, while two parallel edges may form a cycle of length two.

\section{Preliminaries}
All graphs are finite. A signed graph $(G,\sigma)$ consists of a graph $G$ and a signature $\sigma:E(G)\to\{+,-\}$. Write $E^-_\sigma$ and $E^+_\sigma$ for its negative and positive edge sets. For $X\subseteq V(G)$, the cut $\deltaG(X)$ consists of the edges with exactly one endpoint in $X$. Switching at $X$ changes the negative edge set to
\[
 E^-_{\sigma^X}=E^-_\sigma\mathbin\triangle\deltaG(X).
\]
Two signed graphs are switching-isomorphic if an isomorphism of their underlying graphs takes one signature to a switching-equivalent signature.

\begin{definition}
The \emph{frustration index} of $(G,\sigma)$ is
\[
 \ellf(G,\sigma)=\min_{X\subseteq V(G)}\bigl|E^-_\sigma\mathbin\triangle\deltaG(X)\bigr|.
\]
A signature attaining this minimum is a \emph{minimum signature}. The signed graph is \emph{critically $k$-frustrated} if $\ellf(G,\sigma)=k$ and $\ellf(G-e,\sigma)=k-1$ for every edge $e$.
\end{definition}

\begin{definition}
A critically $k$-frustrated signed graph is \emph{decomposable} if its edge set has a partition $E(G)=E_1\dot\cup\cdots\dot\cup E_t$, with $t\geq2$, and there are positive integers $k_1,\ldots,k_t$ summing to $k$ such that every inherited signed subgraph $G[E_i]$ is critically $k_i$-frustrated. Otherwise it is \emph{indecomposable}.
\end{definition}

We use the generalized signed-subdivision convention of \cite{CNSW}. Subdividing a bundle of $s\geq1$ equally signed parallel edges replaces it by two $s$-edge bundles through a new vertex, one positive and the other carrying the original sign, up to switching. A signed graph is \emph{irreducible} if it is not a proper subdivision in this sense. The class $\mathcal L^*(k)$ consists of irreducible indecomposable critically $k$-frustrated signed graphs, up to switching isomorphism.

A cycle is negative if it contains an odd number of negative edges. Switching preserves the sign of every cycle. A cut $\deltaG(X)$ is called \emph{equilibrated} with respect to $\sigma$ if it contains equally many positive and negative edges. For a minimum signature, put
\[
 w(F)=|F\cap E^+_\sigma|-|F\cap E^-_\sigma|.
\]
Then switching gives
\begin{equation}\label{eq:switchweight}
 |E^-_{\sigma^X}|=|E^-_\sigma|+w(\deltaG(X)),\qquad
 w(\deltaG(X))\geq0.
\end{equation}
Thus equilibrated cuts are exactly the cuts of weight zero.

\begin{lemma}\label{lem:partition-index}
For every edge partition $E(G)=E_1\dot\cup\cdots\dot\cup E_t$,
\[
 \ellf(G,\sigma)\geq\sum_{i=1}^t\ellf(G[E_i],\sigma).
\]
If $(G,\sigma)$ is critical and equality holds, then every nonempty part is critical with positive frustration index. If $\sigma$ is minimum, its restriction to every part is minimum.
\end{lemma}
\begin{proof}
Every switching restricts to a switching on each edge-induced part, proving the inequality. Suppose equality holds, and write $k_i=\ellf(G[E_i],\sigma)$. For $e\in E_i$, criticality gives
\[
 k-1=\ellf(G-e,\sigma)\geq \ellf(G[E_i]-e,\sigma)+\sum_{j\ne i}k_j.
\]
Deleting one edge changes the frustration index by at most one, so $\ellf(G[E_i]-e,\sigma)=k_i-1$. In particular, each nonempty part has positive index. If $\sigma$ is minimum, its total of $k=\sum_i k_i$ negative edges is at least the sum of the part indices, and equality forces every restriction to be minimum.
\end{proof}

\begin{lemma}\label{lem:critical-edge-negative}
Every edge of a critically $k$-frustrated signed graph is negative in some minimum signature.
\end{lemma}
\begin{proof}
Choose a switching of $G-e$ with $k-1$ negative edges and extend the switching to $G$. The edge $e$ must be negative, since otherwise $G$ would have a signature with at most $k-1$ negative edges. The extended signature has exactly $k$ negative edges and is minimum.
\end{proof}

\begin{lemma}\label{lem:negative-cycle-cover}
If a critically $k$-frustrated signed graph contains $k$ pairwise edge-disjoint negative cycles, then their edge sets partition $E(G)$.
\end{lemma}
\begin{proof}
Every switching leaves at least one negative edge on each negative cycle, so edge-disjointness gives frustration index at least $k$. If an edge lay outside their union, deleting it would preserve all $k$ negative cycles and hence frustration index at least $k$, contradicting criticality.
\end{proof}

\section{The finiteness conjecture: an infinite family of simple examples}
We prove the following theorem, which disproves Conjecture 1.9 of \cite{CNSW}.

\begin{theorem}\label{thm:infinite}
For every integer $k\geq4$ and every even integer $n\geq4$, there is a connected simple signed graph $(G_{n,k},\sigma_{n,k})\in\mathcal L^*(k)$ such that
\[
 |V(G_{n,k})|=n+2k,\qquad |E(G_{n,k})|=2n+4k-4.
\]
Exactly $2k$ vertices have degree three. Every other vertex has degree four, except for one vertex of degree $2k-4$ (which also has degree four when $k=4$). Consequently, for each fixed $k\geq4$, the class $\mathcal L^*(k)$ contains infinitely many switching-nonisomorphic simple signed graphs.
\end{theorem}

\subsection{The construction}
Fix $k\geq4$, put $r=k-1$, and let $n\geq4$ be even. Take pairwise distinct vertices
\[
 U=\{w,x_0,x_1,\ldots,x_{2r}\},\qquad Y=\{y_1,\ldots,y_n\}.
\]
The graph $G_{n,k}$ has the following edges and no others.

The base edges are the positive cycle
\[
 wx_1x_2\cdots x_{2r}x_0w
\]
and the negative chord $x_0x_1$. The strip edges are all positive and consist of
\[
 y_i y_{i+1}\quad(1\leq i<n),\qquad
 y_i y_{i+2}\quad(1\leq i<n-1).
\]
The negative attachments are
\[
 wy_2,\quad x_3y_1,\quad x_5y_1,\quad
 x_{2i+1}y_n\quad(3\leq i\leq r-1),
\]
and the positive attachments are
\[
 x_4y_{n-1},\qquad x_{2i}y_n\quad(1\leq i\leq r,\ i\ne2).
\]
Empty index ranges contribute no edges. In particular, the signature has $r+1=k$ negative edges.

\begin{proposition}\label{prop:construction-count}
The graph $G_{n,k}$ is connected and simple, with $n+2k$ vertices and $2n+4k-4$ edges. Every vertex of $U$ has degree three. Every $y_i$ with $i<n$ has degree four, and $d(y_n)=2k-4$. All these degrees count distinct neighbors.
\end{proposition}
\begin{proof}
The base cycle and the strip are connected, and the attachments join them. The base and strip have disjoint vertex sets, the chord is not a base-cycle edge, and each base vertex appearing in an attachment has exactly one such attachment. Hence no endpoint pair is repeated and the graph is simple.

There are $2r+2$ base vertices and $n$ strip vertices. The base cycle and chord contribute $2r+3$ edges, the strip contributes $2n-3$, and the attachments contribute $2r$; thus the totals are $n+2r+2=n+2k$ vertices and $2n+4r=2n+4k-4$ edges. There are $r$ negative attachments and the negative chord, hence $k$ negative edges. Each base vertex has its two base-cycle neighbors and one further neighbor, supplied by the chord or an attachment. The strip vertices below $y_n$ have degree four by direct inspection. Finally, $y_n$ has two strip neighbors, $r-1$ positive attachment neighbors, and $r-3$ negative attachment neighbors, so
\[
 d(y_n)=2+(r-1)+(r-3)=2r-2=2k-4.
\]
\end{proof}

\subsection{A negative-cycle double cover}
Since $n$ is even, the strip edges partition into the three positive paths
\[
 P=y_1y_2\cdots y_n,\quad
 Q=y_1y_3\cdots y_{n-1},\quad
 R=y_2y_4\cdots y_n.
\]

\begin{proposition}\label{prop:double-cover}
The signed graph $(G_{n,k},\sigma_{n,k})$ has $2k$ simple negative cycles such that every edge belongs to exactly two of them. In particular, $\ellf(G_{n,k},\sigma_{n,k})=k$.
\end{proposition}
\begin{proof}
Take
\[
 C_0=x_0x_1x_2\cdots x_{2r}x_0,\qquad C_1=wx_0x_1w.
\]
Each contains exactly one negative edge, namely the chord. Define six more cycles by the following table. Each cycle consists of the indicated base path, the attachment edge at each endpoint, and the indicated strip path joining the attachments.
\[
\begin{array}{c|c|c|c}
\text{cycle}&\text{base path}&\text{strip path}&\text{strip endpoints}\\ \hline
D_2&x_2x_3&P&y_n,y_1\\
D_3&x_3x_4&Q&y_1,y_{n-1}\\
D_4&x_4x_5&Q&y_{n-1},y_1\\
D_5&x_5x_6&P&y_1,y_n\\
E_L&wx_1x_2&R&y_2,y_n\\
E_R&wx_0x_{2r}&R&y_2,y_n
\end{array}
\]
Each has exactly one negative attachment edge. For $6\leq i\leq2r-1$, also take
\[
 D_i=y_nx_ix_{i+1}y_n.
\]
These are negative triangles because the attachments at consecutive base vertices have opposite signs. The range is empty when $r=3$. The total number of cycles is $2+6+(2r-6)=2r+2=2k$.

We check the double coverage. Each of $P,Q,R$ is used in exactly two cycles in the table. The chord occurs in $C_0,C_1$. The edges $wx_1,wx_0$ occur respectively in $C_1,E_L$ and $C_1,E_R$; the edges $x_1x_2,x_{2r}x_0$ occur respectively in $C_0,E_L$ and $C_0,E_R$. Every other base-cycle edge $x_ix_{i+1}$, for $2\leq i\leq2r-1$, occurs in $C_0,D_i$. The attachment at $w$ occurs in $E_L,E_R$; those at $x_2,x_{2r}$ occur respectively in $E_L,D_2$ and $D_{2r-1},E_R$; and for $3\leq j\leq2r-1$ the attachment at $x_j$ occurs in $D_{j-1},D_j$. These incidences include the endpoint case $r=3$, where the attachment at $x_6=x_{2r}$ occurs in $D_5,E_R$. Thus every edge occurs exactly twice.

Every one of the $2k$ cycles remains negative after switching, so every switching has at least one negative edge on each cycle. Counting incidences gives at least $2k/2=k$ negative edges. The displayed signature has exactly $k$, proving the assertion.
\end{proof}

\subsection{Criticality, indecomposability, and irreducibility}
For a cut, define its signed weight by
\[
 \omega_\sigma(X)=|\deltaG(X)\cap E^+_\sigma|-|\deltaG(X)\cap E^-_\sigma|.
\]
A cut is equilibrated if this weight is zero.

\begin{lemma}\label{lem:equilibrated-critical}
Let $\sigma$ be a minimum signature with $k$ negative edges. If every positive edge belongs to an equilibrated cut, then $(G,\sigma)$ is critically $k$-frustrated.
\end{lemma}
\begin{proof}
Switching at an equilibrated cut preserves the number of negative edges and changes every positive edge of that cut into a negative edge. Thus every edge is negative in some minimum signature: this is already true for the displayed negative edges, and the hypothesis gives it for every positive edge. Deleting such an edge leaves a signature with $k-1$ negative edges. Conversely, deleting one edge can lower the frustration index by at most one, so the index after deletion is exactly $k-1$.
\end{proof}

\begin{proposition}\label{prop:critical-family}
The signed graph $(G_{n,k},\sigma_{n,k})$ is critically $k$-frustrated.
\end{proposition}
\begin{proof}
Minimum-ness follows from Proposition~\ref{prop:double-cover}. We exhibit equilibrated cuts containing every positive edge.

For $1\leq i\leq n$, let $Y_i=\{y_1,\ldots,y_i\}$, with all base vertices outside. The positive and negative crossing-edge counts are respectively $(2,2)$ for $Y_1$, $(3,3)$ for $Y_i$ when $2\leq i\leq n-2$, $(3,3)$ for $Y_{n-1}$, and $(r,r)$ for $Y_n$. Indeed, for $Y_1$ the two positive strip edges are $y_1y_2,y_1y_3$ and the two negative edges are $x_3y_1,x_5y_1$. For the intermediate prefixes three positive strip edges and the three negative attachments at $y_1,y_2$ cross. For $Y_{n-1}$ the third positive crossing edge is $x_4y_{n-1}$, and the same three negative attachments cross. Finally, $\deltaG(Y_n)$ consists of the $r$ positive and $r$ negative attachments. These cuts cover every strip edge and every positive attachment.

It remains to cover the positive base-cycle edges. For $0\leq j\leq r-1$, put
\[
 L_j=\{w,x_1,\ldots,x_{2j+1}\}.
\]
Also put
\[
 R_0=\{w,x_0\},\qquad
 R_j=\{w,x_0\}\cup\{x_i:2r+1-2j\leq i\leq2r\}\quad(1\leq j\leq r-1).
\]
Every one of these cuts has equally many positive and negative crossing edges: for $L_j$ and $R_j$ the number of each is $j+2$. Their crossing base-cycle edges are, respectively,
\[
 \deltaG(L_j)\cap E(C)=\{wx_0,x_{2j+1}x_{2j+2}\},
\]
\[
 \deltaG(R_0)\cap E(C)=\{wx_1,x_{2r}x_0\},\qquad
 \deltaG(R_j)\cap E(C)=\{wx_1,x_{2r-2j}x_{2r+1-2j}\}.
\]
They cover every positive edge of the base cycle. Lemma~\ref{lem:equilibrated-critical} completes the proof.
\end{proof}

\begin{lemma}\label{lem:cubic-indecomp}
Let $(G,\sigma)$ be critically frustrated. Suppose $U\ne\varnothing$, $G[U]$ is connected, every vertex of $U$ has degree three in $G$, and every negative edge has an endpoint in $U$. Then $(G,\sigma)$ is indecomposable.
\end{lemma}
\begin{proof}
A critical signed graph has no bridge: switching on one side of a bridge can make it positive without affecting the other signs, so deleting it cannot lower the frustration index. Consequently every nonisolated vertex in a critical part has degree at least two. In a critical decomposition, a degree-three vertex cannot have incident edges in two different parts, since each part would then have degree at least two at that vertex. Thus all edges incident with each vertex of $U$ belong to one part. Connectivity of $G[U]$ forces the same part for all vertices of $U$. This part contains every negative edge. Any other part is all-positive and has frustration index zero, contradicting the definition of a decomposition.
\end{proof}

\begin{lemma}\label{lem:irreducible-degree}
If every vertex of a signed graph has at least three distinct neighbors, then it is irreducible under generalized signed subdivision.
\end{lemma}
\begin{proof}
The last vertex inserted in a nonempty sequence of generalized subdivisions has at most two distinct neighbors. Switching does not change adjacency.
\end{proof}

\begin{proof}[Proof of Theorem~\ref{thm:infinite}]
Proposition~\ref{prop:construction-count} gives simplicity, connectivity, the order and size, and the degree assertions. Proposition~\ref{prop:critical-family} proves critical $k$-frustration. The set $U$ induces a connected cycle, every vertex of $U$ is cubic, and every negative edge has an endpoint in $U$. Lemma~\ref{lem:cubic-indecomp} proves indecomposability. Every vertex has at least three distinct neighbors, since $2k-4\geq4$ for $k\geq4$; Lemma~\ref{lem:irreducible-degree} proves irreducibility. Hence $(G_{n,k},\sigma_{n,k})\in\mathcal L^*(k)$. For fixed $k$, distinct even values of $n$ give distinct vertex counts, and therefore pairwise nonisomorphic signed graphs, even up to switching.
\end{proof}

\begin{remark}
For $k=4$, the negative edge set is exactly $\{x_0x_1,wy_2,x_3y_1,x_5y_1\}$. The smallest choice $n=4$ gives a graph with 12 vertices and 20 edges. Increasing $n$ by two adds two vertices and four edges while preserving membership in $\mathcal L^*(4)$.
\end{remark}

\section{The facial structure of indecomposable critically frustrated plane graphs}
We prove Conjecture 1.11 of \cite{CNSW}. Parallel edges and loops are permitted in this section. Isolated vertices are omitted, which changes neither the edge set nor the frustration index or face count.

\begin{theorem}\label{thm:facial}
Let $k\geq1$. Every indecomposable critically $k$-frustrated signed plane graph has exactly $2k$ faces, and the boundary of every face is a negative cycle.
\end{theorem}

\subsection{Plane duality and $T$-joins}
A critically frustrated indecomposable signed graph of positive frustration index is connected. Indeed, frustration indices add over components and over vertex-sums (switch each summand optimally, complementing the switching choice on one summand if necessary to agree at the shared vertex). Lemma~\ref{lem:partition-index} then makes each nonempty component and block critical with positive index, so indecomposability permits only one. A positive loop contradicts criticality. A negative loop contributes one independently of all other edges, so if other edges were present the loop and the remaining edges would give a nontrivial decomposition. Thus a graph with a loop is a single negative loop. Otherwise the graph is loopless, has no bridge, and its facial boundaries are cycles.

Let $D=G^*$ be the plane dual. Let $T\subseteq V(D)$ be the vertices corresponding to the negative faces of a connected signed plane graph. For an even vertex set $T$, a $T$-join is an edge set whose odd-degree vertices are exactly $T$, and a $T$-cut is a cut $\delta_D(S)$ with $|S\cap T|$ odd.

\begin{lemma}\label{lem:dual-join}
The set $T$ is even, and the switching-equivalent negative edge sets of $G$ are exactly the $T$-joins of $D$. In particular, the minimum $T$-join size is $\ellf(G,\sigma)$. If $(G,\sigma)$ is critical, every dual edge belongs to a minimum $T$-join.
\end{lemma}
\begin{proof}
The dual edge set corresponding to $E^-_\sigma$ has odd degree precisely at the negative faces, so it is a $T$-join and $|T|$ is even. An edge set $J$ is another $T$-join exactly when the symmetric difference of $J$ and $E^-_\sigma$ is Eulerian in $D$. By plane cycle-cut duality, this is equivalent to that symmetric difference being a cut of $G$, which is precisely switching equivalence. The last assertion follows from Lemma~\ref{lem:critical-edge-negative}.
\end{proof}

\begin{lemma}\label{lem:tcut-primal}
For every $T$-cut of $D$, its corresponding primal edge set is Eulerian and has an odd number of negative edges. Every switching of any primal subgraph containing this edge set leaves an odd number of negative edges on it.
\end{lemma}
\begin{proof}
Plane duality makes a dual cut Eulerian in the primal. It has odd intersection with $E^-_\sigma$, since the latter is a $T$-join. Every primal cut meets an Eulerian edge set evenly, so switching preserves its negative-edge parity, also when switching is performed in a subgraph containing the entire edge set.
\end{proof}

\subsection{A laminar two-fold packing of dual cuts}
We use Seymour's bipartite $T$-join--$T$-cut packing theorem: in a bipartite graph with an even vertex set $T$ admitting a $T$-join, the minimum cardinality of a $T$-join equals the maximum number of pairwise edge-disjoint $T$-cuts \cite{Seymour}.

A family of sets is laminar if any two members are disjoint or one contains the other; repeated members are allowed and counted with multiplicity.

\begin{lemma}\label{lem:laminar-packing}
Let $D$ be connected, let $T\subseteq V(D)$ be even, and suppose a minimum $T$-join has $k\geq1$ edges. Fix $r\in V(D)$. There is a laminar multiset $\mathcal A=(S_1,\ldots,S_{2k})$ such that $r\notin S_i$, each $S_i$ is $T$-odd, and every edge of $D$ belongs to at most two of the cuts $\delta_D(S_i)$.
\end{lemma}
\begin{proof}
Subdivide every edge of $D$ once to obtain a bipartite graph $D'$, retaining $T$ on the original vertices. A $T$-join in $D'$ uses either both halves of an original edge or neither, because each new subdivision vertex must have even degree in the join. Thus the minimum $T$-join size in $D'$ is $2k$. Seymour's theorem gives $2k$ pairwise edge-disjoint $T$-cuts in $D'$. Intersect their shores with $V(D)$. Their $T$-parities remain odd, and each original edge is crossed by at most two restricted cuts. Complement shores if necessary so that they exclude $r$.

Among all multisets of $2k$ shores with these properties, choose one minimizing
\[
 \Phi(\mathcal A)=\sum_{S\in\mathcal A}|S|(N-|S|),\qquad N=|V(D)|.
\]
If two shores $A,B$ cross, then all three of $A\cap B,A\setminus B,B\setminus A$ are nonempty. If $|A\cap B\cap T|$ is odd, replace one copy each of $A,B$ by $A\cap B,A\cup B$; otherwise replace them by $A\setminus B,B\setminus A$. The new shores remain $T$-odd and exclude $r$. The cut-incidence inequalities, checked edge by edge, show that the total number of selected cuts crossing any edge does not increase. In the first case the potential decreases by $2|A\setminus B||B\setminus A|>0$; in the second it decreases by $2|A\cap B||V(D)\setminus(A\cup B)|>0$, where the last factor is positive because it contains $r$. This contradicts minimality. Hence the family is laminar.
\end{proof}

\begin{lemma}\label{lem:saturation}
If, in addition, every edge of $D$ belongs to some minimum $T$-join, then every edge belongs to exactly two cuts in the multiset of Lemma~\ref{lem:laminar-packing}.
\end{lemma}
\begin{proof}
Let $m(e)\leq2$ be the number of selected cuts containing $e$. For any minimum $T$-join $J$,
\[
 2k\leq\sum_{i=1}^{2k}|J\cap\delta_D(S_i)|
 =\sum_{e\in J}m(e)\leq2|J|=2k.
\]
Thus every edge of every minimum $T$-join has multiplicity two. By hypothesis these joins cover all edges of $D\), so every edge has multiplicity two.
\end{proof}

\subsection{The inclusion tree and its decomposition}
For the laminar multiset $\mathcal A$, form a rooted inclusion tree $R$. There is one node for each occurrence of a shore and a root representing $V(D)$. Equal occurrences are arranged consecutively in a chain. The outermost copy of a shore is attached below the innermost copy of its smallest strict superset, or below the root if there is no such superset. Proper subshores attach below the innermost equal copy. Assign each dual vertex to the innermost occurrence containing it, or to the root if it belongs to none. The preimage of a node is its atom; a node is occupied if its atom is nonempty. Repeated shores create empty intermediate atoms.

For an edge of the tree above the occurrence of $S_i$, the descendant side consists exactly of the vertices in $S_i$. Consequently, for all $x,y\in V(D)$,
\begin{equation}\label{eq:tree-distance}
 d_R(\phi(x),\phi(y))=|\{i:1_{S_i}(x)\ne1_{S_i}(y)\}|.
\end{equation}

\begin{lemma}\label{lem:tree-bipartition}
Assume $D$ is connected and every edge crosses exactly two selected cuts. Then all occupied nodes of $R$ lie in one bipartition class $U$ of the tree, and all nodes in the other class $W$ are empty. Every $w\in W$ has positive even degree. Each dual edge determines a length-two path in $R$ whose unique midpoint lies in $W$.
\end{lemma}
\begin{proof}
By \eqref{eq:tree-distance}, adjacent dual vertices are assigned to tree nodes at distance two. Thus their assigned nodes have the same bipartition color. Connectivity of $D$ puts all occupied nodes in one class $U$. The other class $W$ is empty.

Fix $w\in W$. Each component of $R-w$ contains an odd number of vertices of $T$, because the incident tree edge represents a $T$-cut. These components contain all vertices of $T$, since the atom at $w$ is empty. Hence $d_R(w)\equiv |T|\equiv0\pmod2$. The tree has $2k\geq2$ edges, so the degree is positive. The length-two assertion follows from the distance formula.
\end{proof}

For $w\in W$, let
\[
 E_w=\{xy\in E(D):\text{the tree path from }\phi(x)\text{ to }\phi(y)\text{ has midpoint }w\},
\]
and use the same notation for the corresponding primal edge set. The sets $E_w$ partition the edges. If $a$ is a tree edge incident with $w$, its corresponding dual cut $C_a$ is contained in $E_w$; conversely, every edge of $E_w$ belongs to exactly two such cuts, with $a$ incident to $w$.

\begin{proposition}\label{prop:tree-decomp}
For every $w\in W$, put $q_w=d_R(w)/2$. Then $q_w$ is a positive integer, $(G[E_w],\sigma)$ is critically $q_w$-frustrated, and $\sum_{w\in W}q_w=k$. In particular, if $(G,\sigma)$ is indecomposable, then $|W|=1$.
\end{proposition}
\begin{proof}
Fix $w\in W$. For every tree edge $a$ incident with $w$, the corresponding $T$-cut $C_a$ lies in $E_w$. By Lemma~\ref{lem:tcut-primal}, its primal edge set is Eulerian and has odd negative parity under every switching of $G[E_w]$. If $N_w$ is the negative edge set under any such switching, then
\[
 d_R(w)\leq\sum_{a\ni w}|N_w\cap C_a|=2|N_w|,
\]
where the equality holds because every edge of $E_w$ is counted exactly twice. Minimizing gives $\ellf(G[E_w],\sigma)\geq d_R(w)/2=q_w$.

Every incident cut is nonempty, since it is $T$-odd and $D$ is connected, so every part is nonempty. Every tree edge has exactly one endpoint in $W$, and $|E(R)|=2k$. Therefore
\[
 \sum_{w\in W}q_w=\frac12\sum_{w\in W}d_R(w)=\frac{|E(R)|}{2}=k.
\]
Since the $E_w$ partition $E(G)$, Lemma~\ref{lem:partition-index} gives
\[
 k=\ellf(G,\sigma)\geq\sum_{w\in W}\ellf(G[E_w],\sigma)\geq\sum_{w\in W}q_w=k.
\]
Equality holds throughout. Each part has index $q_w$ and is critical by Lemma~\ref{lem:partition-index}. If there were at least two nodes in $W$, these parts would give a nontrivial critical decomposition. Indecomposability forces $|W|=1$.
\end{proof}

\begin{proof}[Proof of Theorem~\ref{thm:facial}]
If $G$ has a loop, the preceding block observation shows that it is a single negative loop. Its frustration index is one and it has two faces, both bounded by that negative loop, so the result holds.

Otherwise $G$ is connected, loopless, and has cyclic facial boundaries. Choose a minimum signature with negative set $M$, $|M|=k$, and let $D=G^*$ and $T$ be the negative-face set. By Lemmas~\ref{lem:dual-join} and \ref{lem:saturation}, the inclusion-tree construction applies, with exactly $2k$ tree edges and every dual edge crossing exactly two selected cuts. Proposition~\ref{prop:tree-decomp} and indecomposability show that $|W|=1$. Thus $R$ is a star with $2k$ leaves. Its center is empty, and each leaf atom contains an odd number of vertices of $T$, since its incident tree edge represents a $T$-cut. The leaf atoms are disjoint, so $|T|\geq2k$.

On the other hand, a $k$-edge $T$-join has degree at least one at every vertex of $T$, giving $|T|\leq2k$. Hence $|T|=2k$. Every minimum $T$-join has $k$ edges and total degree $2k$, so it has degree exactly one at every vertex of $T$ and zero elsewhere. Thus every minimum $T$-join is a perfect matching on $T$. By Lemma~\ref{lem:dual-join}, every dual edge belongs to such a join. Therefore both endpoints of every dual edge lie in $T$. Since $D$ is connected and has at least two vertices, it has no vertex outside $T$. It follows that
\[
 |F(G)|=|V(D)|=|T|=2k.
\]
All these faces are negative, and their boundaries are cycles, as required.
\end{proof}

\begin{corollary}\label{cor:planar-bounds}
In every minimum signature of an indecomposable critically $k$-frustrated signed plane graph, the negative edge set in the dual is a perfect matching. Equivalently, every face is incident with exactly one negative edge occurrence.
\end{corollary}
\begin{proof}
The theorem gives $T=V(D)$ and $|T|=2k$. The degree count in its proof applies to every minimum $T$-join, and Lemma~\ref{lem:dual-join} identifies these joins with minimum signatures.
\end{proof}

\begin{corollary}\label{cor:planar-size}
For $k\geq2$, every irreducible indecomposable critically $k$-frustrated signed planar graph satisfies
\[
 |V(G)|\leq4k-4,\qquad |E(G)|\leq6k-6.
\]
For each fixed $k$, there are only finitely many such signed planar graphs up to switching isomorphism.
\end{corollary}
\begin{proof}
The graph is connected, loopless and has one block. Criticality excludes bridges and hence degree-one vertices. A degree-two vertex with distinct neighbors can be suppressed, after switching if necessary, as an ordinary signed subdivision, contrary to irreducibility. If its two edges have the same other endpoint, the one-block property forces the whole graph to be a two-edge cycle, whose positive frustration index is one; this is impossible for $k\geq2$. Thus the minimum degree is at least three.

Write $n=|V(G)|$ and $m=|E(G)|$. Theorem~\ref{thm:facial} and Euler's formula give $n-m+2k=2$, so $m=n+2k-2$. The degree bound gives $3n\leq2m$, whence $n\leq4k-4$ and $m\leq6k-6$. Only finitely many signed multigraphs have bounded numbers of vertices and edges. For $k=1$, criticality forces a negative cycle, and irreducibility leaves only a negative loop.
\end{proof}

\section{The maximum degree and its equality characterization}
We prove Conjecture 1.12 of \cite{CNSW}. Graphs in this section may have parallel edges and loops; loops count twice in degrees. No connectedness, irreducibility, or indecomposability assumption is made.

\begin{theorem}\label{thm:degree}
Let $(G,\sigma)$ be critically $k$-frustrated, where $k\geq1$. Then
\[
 d_G(v)\leq2k\qquad\text{for every }v\in V(G).
\]
For a fixed vertex $v$, equality holds if and only if there are negative cycles $C_1,\ldots,C_k$, all containing $v$, such that
\[
 E(G)=E(C_1)\dot\cup\cdots\dot\cup E(C_k).
\]
Consequently, $\Delta(G)\leq2k$, and $\Delta(G)=2k$ precisely when such a cycle partition exists for some vertex.
\end{theorem}

\subsection{Tight cuts and a submodular function}
Fix a minimum signature, and write $B=E^-_\sigma$ and $P=E^+_\sigma$. For an edge set $F$, put $w(F)=|F\cap P|-|F\cap B|$. Equation \eqref{eq:switchweight} shows that every cut has nonnegative weight. A cut of weight zero is called tight.

\begin{lemma}\label{lem:positive-tight}
In a critically frustrated signed graph with a minimum signature, every positive edge belongs to a tight cut. The graph has no positive loops.
\end{lemma}
\begin{proof}
For a positive edge $e$, choose a switching of $G-e$ with $k-1$ negative edges and extend it to $G$. The edge $e$ must then be negative, since otherwise $G$ would have frustration index at most $k-1$. The extended signature is minimum, so the switching cut containing $e$ has weight zero by \eqref{eq:switchweight}. Finally, deleting a positive loop cannot affect the frustration index, so criticality excludes positive loops.
\end{proof}

For $X\subseteq V(G)$, let $B[X]$ denote the negative edges with both endpoints in $X$, including each negative loop once. Let $d_B(x)$ denote negative degree, counting loops twice. Define
\[
 h(X)=|\deltaG(X)\cap P|-\sum_{x\in X}d_B(x)
      =w(\deltaG(X))-2|B[X]|.
\]

\begin{lemma}\label{lem:adjoin-tight}
For every $A\subseteq V(G)$ and every tight shore $Y$,
\[
 h(A\cup Y)\leq h(A).
\]
Consequently, if $U$ is the union of any family of tight shores, then $h(U)\leq h(X)$ for every $X\subseteq U$, and in particular $h(U)\leq0$.
\end{lemma}
\begin{proof}
The positive-edge cut function is submodular, while $X\mapsto\sum_{x\in X}d_B(x)$ is modular. Hence
\[
 h(A\cup Y)+h(A\cap Y)\leq h(A)+h(Y).
\]
If $Z\subseteq Y$ and $Y$ is tight, then $w(\deltaG(Z))\geq0$ and
\[
 h(Z)=w(\deltaG(Z))-2|B[Z]|\geq-2|B[Z]|\geq-2|B[Y]|=h(Y).
\]
Taking $Z=A\cap Y$ proves the inequality. Adjoining the shores one at a time proves the union assertion, starting from any $X\subseteq U$; starting from the empty set gives $h(U)\leq0$.
\end{proof}

\begin{proposition}\label{prop:degree-cuts}
For every vertex $v$, $d_G(v)\leq2k$. If $d_G(v)=2k$, then
\[
 |\deltaG(X)\cap P|\geq\sum_{x\in X}d_B(x)
 \qquad(X\subseteq V(G)\setminus\{v\}).
\]
\end{proposition}
\begin{proof}
Fix $v$, put $W=V(G)\setminus\{v\}$, and let $U$ be the union of all tight shores contained in $W$. By Lemma~\ref{lem:positive-tight}, every positive neighbor of $v$ lies in $U$: orient a tight cut containing its positive edge so that its shore excludes $v$. Put $Z=W\setminus U$. There is no positive edge from $v$ to $Z$. Directly from the definition of $h$,
\[
 h(W)-h(U)=-|E_P(U,Z)|-\sum_{z\in Z}d_B(z)\leq0.
\]
There are no positive loops, and $\sum_xd_B(x)=2k$, so
\[
 h(W)=d_P(v)-2k-d_B(v)=d_G(v)-2k.
\]
Lemma~\ref{lem:adjoin-tight} gives $h(W)\leq h(U)\leq0$, proving the degree bound.

If $d_G(v)=2k$, equality holds throughout. Thus $h(W)=h(U)=0$, there are no positive edges between $U$ and $Z$, and every vertex of $Z$ has negative degree zero. There are also no positive edges from $v$ to $Z$, so $\deltaG(Z)=\varnothing$. Hence $Z$ is itself a tight shore avoiding $v$, and by the definition of $U$ it must be contained in $U$. Since $Z\cap U=\varnothing$, we have $Z=\varnothing$ and $U=W$. Applying the union inequality of Lemma~\ref{lem:adjoin-tight} to any $X\subseteq W$ gives $h(X)\geq h(W)=0$, which is exactly the asserted cut inequality.
\end{proof}

\subsection{Routing negative incidences to a maximum-degree vertex}
\begin{lemma}\label{lem:integral-routing}
Let $H$ be a loopless multigraph, let $v\in V(H)$, and let $t_x$ be a nonnegative integer for each $x\ne v$. If
\[
 |\delta_H(X)|\geq\sum_{x\in X}t_x\qquad(X\subseteq V(H)\setminus\{v\}),
\]
then there is a family of pairwise edge-disjoint paths, all starting at $v$, with exactly $t_x$ paths ending at each $x\ne v$.
\end{lemma}
\begin{proof}
Replace each edge of $H$ by two oppositely directed arcs of capacity one. Add a sink $s$ and an arc $x\to s$ of capacity $t_x$ for each $x\ne v$. Let $D_0=\sum_{x\ne v}t_x$. For a source-sink cut whose sink side contains the original vertex set $X$, its capacity is
\[
 |\delta_H(X)|+\sum_{x\notin X,\ x\ne v}t_x\geq D_0.
\]
Integral max-flow/min-cut gives a flow of value $D_0$, saturating all arcs into the sink. Cancel any simultaneous flow on opposite arcs of a physical edge; this preserves conservation and sink-arc values. Delete directed flow cycles and decompose the remaining integral flow into unit source-sink paths. Removing the final sink arcs gives the required edge-disjoint paths. The case $D_0=0$ is immediate.
\end{proof}

\begin{proof}[Proof of Theorem~\ref{thm:degree}]
The degree bound is Proposition~\ref{prop:degree-cuts}. Suppose now that $d_G(v)=2k$, and retain a minimum signature with negative set $B$. Apply Lemma~\ref{lem:integral-routing} to the positive graph $(V(G),P)$ with demands $t_x=d_B(x)$ for $x\ne v$. Its hypotheses are exactly the cut inequalities of Proposition~\ref{prop:degree-cuts}. The total demand is
\[
 \sum_{x\ne v}d_B(x)=2k-d_B(v)=d_P(v).
\]
Label the paths ending at $x$ by the negative-edge incidences at $x$. A negative loop at $x\ne v$ has two incidences and receives two paths. For each negative-edge incidence at $v$, use a path of length zero.

For each negative edge $e=ab$, traverse the assigned positive path from $v$ to $a$, then $e$, and then the reverse of the assigned path from $v$ to $b$. This gives a closed trail $T_e$ containing $v$ and exactly one negative edge. A negative loop at $v$ is itself such a trail. Since all assigned positive paths are edge-disjoint and every negative edge is used once, the $k$ trails are pairwise edge-disjoint.

A closed trail decomposes into edge-disjoint cycles, and since $T_e$ contains exactly one negative edge, one of these cycles is negative. Choose such a cycle $C_e\subseteq T_e$. The $k$ chosen cycles are edge-disjoint, so Lemma~\ref{lem:negative-cycle-cover} gives
\[
 E(G)=\dot\bigcup_{e\in B}E(C_e).
\]
Every edge of $T_e$ must belong to $C_e$: by the displayed partition it belongs to some chosen cycle, and edge-disjointness of the trails excludes all cycles arising from other trails. Thus $T_e=C_e$ as edge sets, and in particular $C_e$ contains $v$. This proves the required partition into $k$ negative cycles through $v$.

Conversely, if the edge set partitions into $k$ negative cycles all containing $v$, each cycle contributes two to $d_G(v)$, including a loop. Hence $d_G(v)=2k$. This proves the equality characterization.
\end{proof}

\begin{corollary}\label{cor:indecomp-degree}
If $k\geq2$ and $(G,\sigma)$ is indecomposable and critically $k$-frustrated, then
\[
 \Delta(G)\leq2k-1.
\]
\end{corollary}
\begin{proof}
If a vertex had degree $2k$, Theorem~\ref{thm:degree} would partition the edge set into $k$ negative cycles. Each such cycle is critically $1$-frustrated, giving a nontrivial critical decomposition when $k\geq2$.
\end{proof}

\begin{corollary}
If a critically $k$-frustrated signed graph has a vertex of degree $2k$, then every vertex has even degree, all nonisolated vertices lie in the component of that vertex, and in every minimum signature each cycle in the partition of Theorem~\ref{thm:degree} contains exactly one negative edge.
\end{corollary}
\begin{proof}
The graph is an edge-disjoint union of cycles through the stated vertex, so all degrees are even and all nonisolated vertices lie in that component. Every switching leaves at least one negative edge on each of the $k$ cycles. A minimum signature has exactly $k$ negative edges in total, so it has exactly one on each cycle.
\end{proof}

\begin{remark}
The equality characterization is asserted within the class of critically $k$-frustrated signed graphs. A general union of $k$ edge-disjoint negative cycles sharing a vertex need not itself have frustration index $k$; criticality is used both to obtain the tight-shore inequalities and to force the extracted cycles to exhaust the graph.
\end{remark}

\section{Declaration of AI Usage}
The author used ChatGPT 6 in this research. All AI-assisted suggestions and arguments
were carefully reviewed, revised, and independently verified by the author. The author takes full responsibility for the mathematical correctness and content of the manuscript.

\end{document}